\documentclass{amsart}
\usepackage{amssymb}
\usepackage{amsfonts}
\usepackage{hyperref}

\newtheorem{theorem}{Theorem}
\theoremstyle{plain}

\newtheorem{corollary}{Corollary}

\newtheorem{lemma}{Lemma}

\newtheorem{proposition}{Proposition}
\newtheorem{remark}{Remark}

\numberwithin{equation}{section}

\begin{document}
\title[New expansions of the generalized Gr\"{o}tzsch ring function]{New
absolute monotonicity results involving the generalized Gr\"{o}tzsch ring
function with applications}
\author{Miao-Kun Wang}
\address{Department of Mathematics, Huzhou Normal University, Zhejiang,
	China, 313000}
\email{wangmiaokun@huznu.edu.cn;wmk000@126.com}
\urladdr{http://orcid.org/0000-0002-0895-7128}
\thanks{}
\author{Zhen-Hang Yang$^*$}
\address{State Grid Zhejiang Electric Power Company Research Institute, Hangzhou, Zhejiang, China, 310014}
\email{yzhkm@163.com}
\urladdr{http://orcid.org/0000-0002-2719-4728}
\thanks{$^*$Corresponding author: Zhen-Hang Yang(yzhkm@163.com; yang\_zhenhang@zj.sgcc.com.cn)}
\date{September 24, 2026}
\dedicatory{}
\thanks{}

\begin{abstract}
For $a\in(0,1/2]$ and $r\in(0,1)$, define the generalized Gr\"{o}tzsch ring
function 
\begin{equation*}
\mu_{a}(r)=\frac{\pi}{\sin{\pi a}}\frac{_{2}F_{1}(a,1-a;1;1-r^2)}{%
_{2}F_{1}(a,1-a;1;r^2)},
\end{equation*}
which is the generalization of the conformal modulus $\mu(r)$ of the plane Gr%
\"{o}tzsch ring $\mathbb{B}^2\setminus[0,r]$. By analyzing the sign
properties of the Macluarin coefficients of the functions $x\mapsto
1/_{2}F_{1}(a,1-a;1;x)^2$ and $x\mapsto 1/[\sqrt{1-x}_{2}F_{1}(a,1-a;1;x)^2]$%
, we derive three new power series expansions of $\mu_{a}(r)$. These
expansions enable us to prove that $\mu_{a}(r)+\ln(r/r^{\prime })$, $-\frac{%
\mbox{d}\left[\mu_{a}(r)-\mathrm{arctanh}{r^{\prime }}\right]}{\mbox{d}r}$
and $\left[\mu_{a}(r)-\mathrm{arctanh}{r^{\prime }}\right]/r^{\prime }$ are
absolutely monotonic on $(0,1)$, where $r^{\prime }=\sqrt{1-r^2}$. We
further establish additional absolute monotonicity results involving $%
\mu_{a}(r)$, and new asymptotic bounds for both $\mu_{a}(r)$ and the
solution to Ramanujan's modular equation. Our results improve and extend
several known monotonicity, convexity and bounding results for $\mu_{a}(r)$.
\end{abstract}

\maketitle

\section{Introduction}

A function $f$ is called absolutely monotonic (\textbf{AM}) on an interval $I
$ if it has nonnegative derivatives of all orders on the interval, that is,%
\begin{equation*}
f^{\left( k\right) }\left( x\right) \geq 0\text{ for }k\in \mathbb{N}_{0}=%
\mathbb{N\cup }\left\{ 0\right\} \text{ and }x\in I
\end{equation*}%
(see \cite{Widder-LT-PUP-1946}). Clearly, if $f\left( x\right)
=\sum_{n=0}^{\infty }a_{n}x^{n}$ is convergent on $\left( 0,r\right) $, then 
$f\left( x\right) $ is AM on $\left( 0,r\right) $ if and only if $a_{n}\geq
0 $ for all $n\geq 0$.

Recall that a function $f$ is said to be completely monotonic (\textbf{CM})
on an interval $I$ if $f$ has derivatives of all orders on $I$ and satisfies 
\begin{equation*}
\left( -1\right) ^{k}f^{\left( k\right) }\left( x\right) \geq 0\text{ \ for }
k\in \mathbb{N}_{0} \text{ and }x\in I
\end{equation*}%
(see \cite{Widder-LT-PUP-1946,Miller-ITSF-12-2001}).

For $a,b,c\in\mathbb{R}$ with $-c\in \mathbb{N}_{0}$, the Gaussian
hypergeometric function $_{2}F_{1}\left( a,b;c;x\right) $ is defined on $%
x\in \left( -1,1\right)$ by 
\begin{equation*}
_{2}F_{1}\left(a,b;c;x\right)\equiv F\left(a,b;c;x\right)
=\sum_{n=0}^{\infty }\frac{\left( a\right) _{n}\left( b\right) _{n}}{\left(
c\right) _{n}}\frac{x^{n}}{n!},
\end{equation*}%
where $\left( a\right) _{n}=\Gamma \left( n+a\right) /\Gamma \left( a\right) 
$ and $\Gamma (x)=\int_{0}^{\infty }t^{x-1}e^{-t}dt$ $(x>0)$ is the gamma
function. When $c=a+b$, $F\left( a,b;a+b;x\right) $ is called zero-balance
hypergeometric function, which satisfies Ramanujan asymptotic formula%
\begin{equation*}
F\left( a,b;a+b;x\right) \thicksim \frac{R\left( a,b\right) -\ln t}{B\left(
a,b\right) }+O\left( t\ln t\right) \text{ \ as }t=1-x\rightarrow 0,
\label{F-af}
\end{equation*}%
where%
\begin{equation*}
B\equiv B\left( a,b\right) =\frac{\Gamma \left( a\right) \Gamma \left(
a\right) }{\Gamma \left( a+b\right) }\text{ \ (}a,b>0\text{)}
\end{equation*}%
is the beta function,%
\begin{equation*}
R\equiv R\left( a,b\right) =-\psi \left( a\right) -\psi \left( b\right)
-2\gamma ,
\end{equation*}%
$\psi \left( x\right) $ is the psi function, and $\gamma $ is the
Euler--Mascheroni constant.

For $a,b>0$ and $r\in(0,1)$, the generalized Gr\"{o}tzsch ring function with
two parameters $\mu _{a,b}\left( r\right) $ is defined by 
\begin{equation*}
\mu _{a,b}\left( r\right) =\frac{B\left( a,b\right) }{2}\frac{F\left(
a,b;a+b;1-r^{2}\right) }{F\left( a,b;a+b;r^{2}\right)}  \label{mua,b}
\end{equation*}%
(see \cite{Heikkala-JMAA-338-2008}, \cite{Heikkala-CMFT-9-2009}, \cite%
{Bhayo-PEMS-55-2012}). In this paper, we are interested in the special
cases: $b=1-a$, $a\in (0,1/2]$. In such case, we denote by%
\begin{equation*}
B\left( a\right) =B\left( a,1-a\right) =\frac{\pi }{\sin \pi a}\text{ and }%
R\left( a\right) =R\left( a,1-a\right) =-\psi \left( a\right) -\psi \left(
1-a\right) -2\gamma ,
\end{equation*}%
while%
\begin{equation*}
\mu _{a}\left( r\right) \equiv \mu _{a,1-a}\left( r\right) =\frac{\pi }{%
2\sin \pi a}\frac{F\left( a,1-a;1;1-r^{2}\right) }{F\left(
a,1-a;1;r^{2}\right) }  \label{mua}
\end{equation*}%
is called generalized Gr\"{o}tzsch ring (GGR) function (see \cite[Eq. (1.5)]%
{Qiu-JMA-30-1999} \cite{Anderson-PJM-192-2000}). The GGR function has the
derivative formula 
\begin{equation}
\frac{d}{dr}\mu _{a}\left( r\right) =-\frac{1}{rr^{\prime 2}F\left(
a,1-a;1;r^{2}\right) ^{2}},  \label{dmua}
\end{equation}%
where and in what follows $r^{\prime }=\sqrt{1-r^{2}}$, and the asymptotic
formulas%
\begin{equation}
\mu _{a}\left( r\right) \sim \frac{R\left( a\right) }{2}-\ln r\text{ \ as }%
r\rightarrow 0^{+}\text{ and }\mu _{a}\left( r\right) \rightarrow 0\text{ as 
}r\rightarrow 1^{-}  \label{mu-af}
\end{equation}
(see \cite[p.88, Corollary]{Berndt-RN-II-1987}, \cite[Theorem 5.5(6)]%
{Anderson-PJM-192-2000}).

It is worth mentioning that for $a=1/2$, $\mu_{a}(r)=\mu(r)$, the conformal
modulus of the plane Gr\"{o}tzsch ring $\mathbb{B}^2\setminus[0,r]$, where $%
\mathbb{B}^2$ denotes the unit disk. The function $\mu(r)$ plays a vital
role on the representation of conformal invariants and estimates of
distortion functions in quasiconformal mappings (see \cite[Chapter 5]%
{AVV1997}). On the other hand, employing GGR function $\mu_{a}(r)$,
Ramanujan's generalized modular equation with signature $1/a(a\in (0,1/2])$
and degree $p(p>0)$ can be written as 
\begin{equation}
\mu_{a}(s)=p\mu_{a}(r).  \label{eq.mfc}
\end{equation}
The solution to $\eqref{eq.mfc}$ is 
\begin{equation*}
s\equiv \varphi_{K}(a,r)=\mu_{a}^{-1}(\mu_{a}(r)/K), \quad K=1/p
\end{equation*}
(see \cite{Anderson-PJM-192-2000}), which obviously depends on the analytic
properties of $\mu_{a}(r)$.

Motivated by the significant applications of GGR function to Ramanujan's
modular equation and quasiconformal mappings, considerable work concerning
GGR function $\mu_{a}(r)$ has been conducted, and numerous properties of $%
\mu_{a}(r)$ have been established in the literature; see for example, \cite[%
Theorems 1.1--1.4]{Qiu-JMA-30-1999}, \cite[Theorems 1.14, 1.18, 1.22, 1.23,
1.28]{Qiu-FM-12-2000}, \cite[Theorems 5.5 and 5.6]{Anderson-PJM-192-2000}, 
\cite{Ma-AMJCU-31-2016}, \cite{WCZ-Ramanujan-2019}, \cite{Wang-PM-9-2019}, 
\cite{Wang-OM-17-2019}, \cite{Zhao-CMFT-22-2022}, \cite{Wang-PAMS-154-2026}.
We list some of which below.

P1. The function $r\mapsto \mu _{a}\left( 1/r\right) /\ln r$ is strictly
decreasing and convex from $(1,\infty )$ onto $(1,\infty )$ \cite[Theorem
1.2 (2)]{Qiu-JMA-30-1999}. The function $r\mapsto \mu _{a}\left( r\right)
/\ln \left( 1/r\right) $ is invreasing on $\left( 0,1\right) $ \cite[Theorem
5.5 (4)]{Anderson-PJM-192-2000}, but is neither concave nor convex on $(0,1)$
\cite[Theorem 1.2 (2)]{Qiu-JMA-30-1999}.

P2. The function $r\mapsto \mu _{a}\left( r\right) /\left( R(a)/2-\ln
r\right) $ is strictly decreasing and concave on $(0,1)$ \cite[Theorem 1.2
(3)]{Qiu-JMA-30-1999}.

P3. The function $r\mapsto \mu _{a}\left( e^{-r}\right) $ is strictly
increasing and concave on $\left( 0,1\right) $ \cite[Theorem 1.3 (1)]%
{Qiu-JMA-30-1999}.

P4. The function $r\mapsto \mu _{a}\left( r\right) +\ln \left( r/r^{\prime
}\right) $ is strictly increasing and convex from $\left( 0,1\right) $ \cite[%
Theorem 1.4 (2)]{Qiu-JMA-30-1999}.

P5. The function $r\mapsto re^{\mu _{a}\left( r\right) }$ is strictly
decreasing and concave on $(0,1)$ \cite[Theorem 1.4 (3)]{Qiu-JMA-30-1999},
and the function $r\mapsto [e^{R(a)/2}-re^{\mu_{a}(r)}]/r^2$ is strictly
increasing on $(0,1)$. \cite[Theorem 3.6(2)]{WCZ-Ramanujan-2019}.

P6. The function $r\mapsto \left( e^{R\left( a\right) /2-\ln 2}-e^{\mu
_{a}\left( r\right) -{\mathrm{arctanh}}r^{\prime }}\right) /r^{2}$ is
strictly increasing on $(0,1)$ \cite[Theorem 3.1]{Wang-PM-9-2019}.

P7. The function $r\mapsto \mu _{a}\left( r\right) -{\mathrm{arctanh}}%
r^{\prime } $ is strictly decreasing and concave on $\left( 0,1\right) $ 
\cite[Theorem 1.23 (1)]{Qiu-FM-12-2000}.

P8. For $t\in \left( 0,1\right) $, the functions $r\mapsto \mu _{a}\left(
rt\right) -\mu _{a}\left( r\right) $ and $r\mapsto \mu _{a}\left( rt\right)
/\mu _{a}\left( r\right) $ are both strictly increasing on $\left(
0,1\right) $ \cite[Theorem 1.23 (2)]{Qiu-FM-12-2000}.

P9. The function $r\mapsto \mu _{a}\left( r\right) +\ln r$ is decreasing and
convex on $\left( 0,1\right) $ \cite[Theorem 5.5 (2)]{Anderson-PJM-192-2000}.

P10. The function $r\mapsto \lbrack R(a)/2-(\mu _{a}\left( r\right) +\ln
r)]/r^{2}$ is increasing on $(\left( 0,1\right) $ \cite[Theorem 5.5 (9)]%
{Anderson-PJM-192-2000}.

Very recently, Wang and Yang \cite[Proposition 7]{Wang-PAMS-154-2026} (see
also \cite{Bao-AMS-CS-2026}) established a power series representation of
GGR function $\mu _{a}\left( r\right) $:%
\begin{equation}
\mu _{a}\left( r\right) =\frac{R\left( a\right) }{2}-\ln
r-\sum_{n=1}^{\infty }\frac{\theta _{n}}{2n}r^{2n},  \label{mua-ps0}
\end{equation}%
with $\theta _{0}=1$ and $\theta _{n}\equiv \theta _{n}\left( a\right) >0$
for $n\geq 1$. Precisely, $\theta _{n}$ is the Maclaurin coefficients of the
function $T\left( x\right) $ defined by%
\begin{equation}
T\left( x\right) =\frac{1}{\left( 1-x\right) F\left( a,1-a;1;x\right) ^{2}}%
=1+\sum_{n=1}^{\infty }\theta _{n}x^{n},  \label{Tx}
\end{equation}%
which has the explicit recurrence formula that 
\begin{equation*}
\theta _{n}=\sum_{k=1}^{n}\left( u_{k-1}-u_{k}\right) \theta _{n-k},
\label{thn}
\end{equation*}%
where%
\begin{equation*}
u_{n}=\sum_{k=0}^{n}\frac{\left( a\right) _{k}\left( a\right) _{n-k}\left(
1-a\right) _{k}\left( 1-a\right) _{n-k}}{\left( k!\left( n-k\right) !\right)
^{2}},
\end{equation*}%
and $\theta_{n}$ satisfies 
\begin{equation*}
\sum_{n=1}^{\infty }\frac{\theta _{n}}{2n}=\frac{R\left( a\right) }{2}.
\label{sth=}
\end{equation*}%
When $a=1/2$, (\ref{mua-ps0}) reduces to \cite[Theorem 1.1]{Yang-PEMS-2024}.
Using (\ref{mua-ps0}), the authors showed that

P9'. The function $r\mapsto -\left( \mu _{a}\left( r\right) +\ln r\right)
^{\prime }$ is AM on $\left( 0,1\right) $, which extends P9 \cite[Theorem
5.5 (2)]{Anderson-PJM-192-2000}.

P10'. The function $r\mapsto \lbrack R(a)/2-(\mu _{a}\left( r\right) +\ln
r)]/r^{2}$ is AM on $(0,1)$, which extends P10 \cite[Theorem 5.5 (9)]%
{Anderson-PJM-192-2000}.

Further, Wang and Yang \cite[Corollary 4]{Wang-PAMS-154-2026} proved the
following properties.

P11. For every $m\in \mathbb{N}_{0}$, $\mu _{a}^{\left( 2m+1\right) }\left(
r\right) <0$ and $\left[ \mu _{a}\left( \sqrt{r}\right) \right] ^{\left(
2m+1\right) }<0$ for $r\in \left( 0,1\right) $.

P12. The function $r\mapsto \exp \left( -2\mu _{a}\left( r\right) \right) $
is AM on $\left( 0,1\right) $.

P13. The function $t\mapsto \mu _{a}\left( e^{-t}\right) /t$ is CM on $%
\left( 0,\infty \right) $.

P14. The function $t\mapsto 1-\mu _{a}\left( e^{-t}\right) /\left[ t+R\left(
a\right) /2\right] $ is CM on $\left( 0,\infty \right) $.

\begin{remark}
(i) Let $t=t\left( r\right) =\ln r$, $r>1$. Then $t\left( r\right) >0$ and $%
t^{\prime }\left( r\right) =1/r$ is CM on $\left( 1,\infty \right) $.
Applying \cite[Lemma 2.4]{Yang-PEMS-2024} to P13 yields that $t\mapsto \mu
_{a}\left( 1/r\right) /\ln r$ is also CM on $\left( 1,\infty \right) $. This
extends P1 \cite[Theorem 1.2 (2)]{Qiu-JMA-30-1999}.

(ii) Taking $t=\alpha \ln \left( 1/r\right) $, $\alpha >0$, $r\in \left(
0,1\right) $ in P13 gives that $\alpha \mapsto \mu _{a}\left( r^{\alpha
}\right) /\left( \alpha \ln \left( 1/r\right) \right) $ is CM on $\left(
0,\infty \right) $. This extends \cite[Theorem 1.6]{Yang-PEMS-2024}, where
the authors verified the conjecture made by Alzer and Richards \cite[p. 140]%
{Alzer-JMAA-432-2015}.

(iii) By (\ref{mua-ps0}), we have%
\begin{equation*}
\mu _{a}\left( e^{-r}\right) =\frac{R\left( a\right) }{2}+r-\sum_{n=1}^{%
\infty }\frac{\theta _{n}}{2n}e^{-2nr},
\end{equation*}%
which satisfies $\frac{d}{dr}\mu _{a}\left( e^{-r}\right) >0$, $\frac{d^{2}}{%
dr^{2}}\mu _{a}\left( e^{-r}\right) <0$ for $r>0$. Further, we have $\left(
-1\right) ^{k-1}\frac{d^{k}}{dr^{k}}\mu _{a}\left( e^{-r}\right) >0$ for $r>0
$ and $k\in \mathbb{N}$. This extends P3 \cite[Theorem 1.3 (1)]%
{Qiu-JMA-30-1999}.
\end{remark}

The aim of this paper is to derive other power series representations of the
GGR function $\mu _{a}\left( r\right) $, whose Maclaurin coefficients are
either all positive or all negative. In Section 3, we prove that the
functions%
\begin{align*}
r& \mapsto \mu _{a}\left( r\right) +\ln \frac{r}{r^{\prime }}, \\
r& \mapsto \frac{R\left( a\right) /2-\ln 2+{\mathrm{arctanh}}r^{\prime }-\mu
_{a}\left( r\right) }{r^{2}}, \\
r& \mapsto \frac{\mu _{a}\left( r\right) -{\mathrm{arctanh}}r^{\prime }}{%
r^{\prime }}
\end{align*}%
are AM on $(0,1)$.

Making use of (\ref{mua-ps0}) and these new power series representations of
the GGR function $\mu_{a}\left(r\right)$, we establish several further
absolute monotonicity results related GGR function $\mu_{a}\left(r\right) $,
extending previously known monotonicity and convexity properties.
Furthermore, we derive new bounds for $\mu_{a}(r)$ and $\varphi_{K}(a,r)$,
and verify a conjecture concerning the decreasing property of the sequence $%
\{\theta_{n}\}$ defined in \eqref{mua-ps0} for $a=1/2$.

\medskip

\section{Preliminaries}
To obtain new absolute monotonicity results for $\mu _{a}\left( r\right) $,
we need to investigate the absolute monotonicity of the functions%
\begin{equation*}
x\mapsto \frac{1}{F\left( a,1-a;1;x\right) ^{2}}\text{ \ and \ }x\mapsto 
\frac{1}{\sqrt{1-x}F\left( a,1-a;1;x\right) ^{2}}
\end{equation*}%
which is contained in the following proposition.

\begin{proposition}
\label{P1}Let%
\begin{align}
S\left( x\right) & =\frac{1}{\sqrt{1-x}F\left( a,1-a;1;x\right) ^{2}}%
=1+\sum_{n=1}^{\infty }s_{n}x^{n},  \label{Sx} \\
V\left( x\right) & =\frac{1}{F\left( a,1-a;1;x\right) ^{2}}%
=1-\sum_{n=1}^{\infty }v_{n}x^{n}.  \label{Vx}
\end{align}%
where $s_{n}\equiv s_{n}\left( a\right) $ and $v_{n}\equiv v_{n}\left(
a\right) $ denote the Maclaurin coefficients of the functions $S\left(
x\right) $ and $V\left( x\right) $. Then $s_{1}\geq 0$ and $s_{n}>0$ for $n\geq 2$, $v_{n}>0$ for $n\geq 1$ and%
\begin{equation}
\sum_{n=1}^{\infty }v_{n}=1.  \label{svn=1}
\end{equation}%
In other words, the functions $-V^{\prime }\left( x\right) $ and $S\left(
x\right) $ are AM on $\left( 0,1\right) $.
\end{proposition}

\begin{remark} We claim that the power series of $S(x)$ and $V(x)$ both converge on $(-1,1)$. To prove this claim, it suffices to show that the complex function $z\mapsto F(a,1-a;1;z)$ is zero-free in the unit disk.

Let $a\in(0,1/2]$ and $U=\{z:|z|<1\}$. Then $F(a,1-a;1;z)$
maps $U$ into the right half-plane; that is, $\Re F(a,1-a;1;z)>0, z\in U$.
Indeed, since $1>1-a>0$, the Euler integral representation gives
\begin{equation*}
F(a,1-a;1;z)=\int_0^1 (1-tz)^{-a}\,d\mu(t),
\end{equation*}
where $\mu$ is the probability measure with the Beta-$(1-a,a)$ distribution. For $t\in[0,1]$ and $z\in U$, we have $|tz|<1$, so $1-tz$ lies in the right half-plane and $|\arg(1-tz)|<{\pi}/{2}$.
Because $0<a\le 1/2$, $|a\arg(1-tz)|<{a\pi}/{2}\le {\pi}/{4}$.
Hence
\begin{equation*}
\Re (1-tz)^{-a}=|1-tz|^{-a}\cos\bigl(a\arg(1-tz)\bigr)>0.
\end{equation*}
	Integrating with respect to the probability measure $\mu$, we derive that
	\begin{equation*}
		\Re F(a,1-a;1;z)=\int_0^1 \Re (1-tz)^{-a}\,d\mu(t)>0
	\end{equation*}
	for all $z\in U$, which yields that $F(a,1-a;1;z)$ has no zeros in the unit disk $U$.
\end{remark}

\begin{remark}
In the proof of Theorem 1.1 in \cite{Yang-PEMS-2024}, we used the power series expansion of $r\mapsto 1/[(1-r^2)F(1/2,1/2;1;r^2)^2]$ to establish the power series formula for the Gr\"{o}tzsch ring function $\mu(r)$. However, \cite{Yang-PEMS-2024} did not rigorously justify the radius of convergence of this power series. The above Remark 2 shows that the radius is $1$, so the proof of the series expansion for $\mu(r)$ in \cite{Yang-PEMS-2024} is correct. Similarly, in the proof of Proposition 7 in \cite{Wang-PAMS-154-2026} (equality \eqref{mua-ps0}), we also need the radius of convergence of the power series of $T(x)$ defined by \eqref{Tx} to be $1$ in order to obtain the power series expansion of $\mu_a(r)+\ln r$. The above Remark 2 also remedies this deficiency.
\end{remark}

The following lemmas are needed to prove Proposition \ref{P1}.

\begin{lemma}[{\protect\cite[Lemma 2.3]{Richards-PAMS-6-2019}}]
\label{L-R}Suppose $a,b>0$ and $ab/\left( a+b\right) \leq q\leq 1$. Define 
\begin{equation}
\mathcal{F}_{q,a,b}\left( x\right) =\left( 1-x\right) ^{q}F\left(
a,b;a+b;x\right) .  \label{Fq,a,b}
\end{equation}%
Then $-\mathcal{F}_{q,a,b}^{\prime }$ is AM on $(0,1)$. 
\end{lemma}

\begin{lemma}[{\protect\cite[Lemma 10]{Yang-AADM-19-2025}\protect\cite[%
Property 2.4]{Yang-ITSF-13-2026}}]
\label{L--h'-1/h-am}If $h>0$ and $-h^{\prime }$ is AM on the interval $I$,
then $1/h$ and $-\left( \ln h\right) ^{\prime }$ are also AM on $I$.
Furthermore, for any $p>0$, the function $1/h^{p}$ is AM on $I$.
\end{lemma}

We are now in a position to prove Proposition \ref{P1}.

\begin{proof}[Proof of Proposition \protect\ref{P1}]
(i) We first prove that $S\left( x\right) $ is AM on $\left( 0,1\right) $.
Taking $b=1-a$ and $q=1/4$ in Lemma \ref{L-R} yields that $-\mathcal{F}%
_{1/4,a,1-a}^{\prime }$ is AM on $(0,1)$. By Lemma \ref{L--h'-1/h-am}, the
function $1/\mathcal{F}_{1/4,a,1-a}$ is AM on $\left( 0,1\right) $, and so is%
\begin{equation}\label{eq.1/f1/4}
\left( \frac{1}{\mathcal{F}_{1/4,a,1-a}\left( x\right) }\right) ^{2}=\frac{1%
}{\sqrt{1-x}F\left( a,1-a;1;x\right) ^{2}}=S\left( x\right) .
\end{equation}
Moreover, expanding $1/\mathcal{F}_{1/4,a,1-a}$ yields
\begin{equation*}
\frac{1}{\mathcal{F}_{1/4,a,1-a}\left(x\right)}=1+\frac{(1-2a)^2}{4}x+\frac{1}{32}\left[\frac{3}{2}(1-2a)^4+3(1-2a)^2+\frac{1}{2}\right]x^2+\cdots.
\end{equation*}
It follows from \eqref{eq.1/f1/4} that $s_{1}\geq 0$, $s_{n}>0$ for all $n\geq 2$. In particular, $s_{1}=0$ if and only if $a=1/2$. 

(ii) We next prove that $-V^{\prime }\left( x\right) $ is AM on $\left(
0,1\right) $. Differentiation yields%
\begin{eqnarray*}
-\frac{V^{\prime }\left( x\right) }{2a\left( 1-a\right) } &=&\frac{F\left(
a+1,2-a;2;x\right) }{F\left( a,1-a;1;x\right) ^{3}}=\frac{F\left(
1-a,a;2;x\right) }{\left( 1-x\right) F\left( a,1-a;1;x\right) ^{3}} \\
&=&\frac{1}{\left( 1-x\right) ^{1/4}}\left( \frac{1}{\left( 1-x\right)
^{1/4}F\left( a,1-a;1;x\right) }\right) ^{3}F\left( 1-a,a;2;x\right) .
\end{eqnarray*}%
Clearly,  $\left( 1-x\right) ^{-1/4}$ and $F\left( 1-a,a;2;x\right)$ are AM on $\left(0,1\right)$ and all the coefficients of their Maclaurin expansions are positive; we have
just proven that $1/\mathcal{F}_{1/4,a,1-a}\left(x\right)$ is AM on $\left( 0,1\right) $. Then, $-V^{\prime }\left( x\right) $ is AM on $\left(0,1\right)$, and $v_{n}>0$ for $n\geq 1$.

This completes the proof.
\end{proof}

To prove Theorem \ref{T2}, we need the following two lemmas, where the first
lemma follows from the asymptotic formulas (\ref{mu-af}). 

\begin{lemma}
It holds that%
\begin{align}
\lim_{r\rightarrow 0^{+}}\left( \mu _{a}\left( r\right) -{\mathrm{arctanh}}%
r^{\prime }\right) =& \frac{R\left( a\right) }{2}-\ln 2,  \label{mua-arth-l0}
\\
\lim_{r\rightarrow 1^{-}}\left( \mu _{a}\left( r\right) -{\mathrm{arctanh}}%
r^{\prime }\right) =& 0.  \label{mua-arth-l1}
\end{align}
\end{lemma}

\begin{lemma}
For $n\in \mathbb{N}_{0}$, we have%
\begin{equation}
\int \frac{r^{2n+1}}{\sqrt{1-r^{2}}}dr=-\frac{\sqrt{1-r^{2}}}{\left(
2n+1\right) W_{n}}\sum_{k=0}^{n}W_{k}r^{2k},  \label{sr}
\end{equation}%
where $W_{k}$ is the Wallis ratio.
\end{lemma}

\begin{proof}
It was listed in (\cite[Eq. (2.511) (3)]{Gradshtein-TISP-API-1994}) that%
\begin{equation*}
\int \left( \sin ^{2n+1}x\right) dx=-\frac{\cos x}{2n+1}\frac{\Gamma \left(
n+1\right) }{\Gamma \left( n+1/2\right) }\sum_{k=0}^{n}\frac{\Gamma \left(
k+1/2\right) }{\Gamma \left( k+1\right) }\sin ^{2k}x.
\end{equation*}%
Making a change of variable $r=\sin x$ gives (\ref{sr}).
\end{proof}

\medskip
\section{New power series expansion of $\protect\mu _{a}\left( r\right) $}

Using the equation (\ref{dmua}) with the absolute monotonicity of $%
-V^{\prime }\left( x\right) $ (by Proposition \ref{P1}), we obtain the first
new power series expansion involving $\mu _{a}\left( r\right) $.

\begin{theorem}
\label{T1}Let $v_{n}$ be defined by (\ref{Vx}) for $a\in (0,1/2]$. Then we
have%
\begin{equation}
\mu _{a}\left( r\right) =\frac{R\left( a\right) }{2}-\ln \frac{r}{r^{\prime }%
}+\sum_{n=1}^{\infty }\frac{\vartheta _{n}}{2n}r^{2n},  \label{mua-ps1}
\end{equation}%
where $\vartheta _{n}=\sum_{k=1}^{n}v_{k}$ with $v_{k}>0$ and $%
\sum_{k=1}^{\infty }v_{k}=1$. Consequently, the function $r\mapsto \mu
_{a}\left( r\right) +\ln \left( r/r^{\prime }\right) $ is AM on $(0,1)$.
\end{theorem}

\begin{proof}
Applying (\ref{Vx}) to the equation (\ref{dmua}) gives%
\begin{equation}
\frac{d}{dr}\mu _{a}\left( r\right) =-\frac{1}{rr^{\prime 2}F\left(
a,1-a;1;r^{2}\right) ^{2}}=-\frac{1}{r\left( 1-r^{2}\right) }+\frac{1}{%
r\left( 1-r^{2}\right) }\sum_{n=1}^{\infty }v_{n}r^{2n},  \label{dmua-ps1}
\end{equation}%
where $v_{n}>0$ for $n\geq 1$ and $\sum_{n=1}^{\infty }v_{n}=1$ by
Proposition \ref{P1}. Since%
\begin{equation*}
\frac{1}{r\left( 1-r^{2}\right) }\sum_{n=1}^{\infty
}v_{n}r^{2n}=\sum_{n=1}^{\infty }\left( \sum_{k=1}^{n}v_{k}\right) r^{2n-1}
\end{equation*}%
and%
\begin{equation*}
\frac{d}{dr}\ln \frac{r^{\prime }}{r}=-\frac{1}{r\left( 1-r^{2}\right) },
\end{equation*}%
then from equation (\ref{dmua-ps1}) we obtain 
\begin{equation*}
\frac{d}{dr}\left[ \mu _{a}\left( r\right) +\ln \frac{r}{r^{\prime }}\right]
=\sum_{n=1}^{\infty }\left( \sum_{k=1}^{n}v_{k}\right) r^{2n-1}.
\end{equation*}%
Integrating over $\left[ 0,r\right] $ with the first asymptotic formula of (%
\ref{mu-af}) leads to%
\begin{equation*}
\mu _{a}\left( r\right) +\ln \frac{r}{r^{\prime }}-\frac{R\left( a\right) }{2%
}=\sum_{n=1}^{\infty }\frac{\sum_{k=1}^{n}v_{k}}{2n}r^{2n},
\end{equation*}%
which implies (\ref{mua-ps1}).

This completes the proof.
\end{proof}

\begin{remark}
Theorem \ref{T1} is obviously an extension of P4 \cite[Theorem 1.4 (2)]%
{Qiu-JMA-30-1999}.
\end{remark}

\begin{remark}
The known power series expansion (\ref{mua-ps0}) can be derived from the
first new one (\ref{mua-ps1}). In fact, since%
\begin{equation*}
\frac{1}{2}\ln \left( 1-r^{2}\right) =-\sum_{n=1}^{\infty }\frac{r^{2n}}{2n},
\end{equation*}%
(\ref{mua-ps1}) can be written as%
\begin{equation}
\mu _{a}\left( r\right) =\frac{R\left( a\right) }{2}-\ln
r-\sum_{n=1}^{\infty }\frac{1-\vartheta _{n}}{2n}r^{2n},  \label{mua-ps1e}
\end{equation}%
where%
\begin{equation*}
1-\vartheta _{n}=1-\sum_{k=1}^{n}v_{k}=\sum_{k=n+1}^{\infty }v_{k}\in(0,1).
\end{equation*}
\end{remark}

\begin{remark}
\label{R-thn-varn}In \cite[Conjecture 3.1.]{Yang-PEMS-2024}, the authors
conjectured that the sequence $\left\{ \theta _{n}\right\} _{n\geq 0}$ for $%
a=1/2$ is strictly decreasing. Now, comparing (\ref{mua-ps0}) and (\ref%
{mua-ps1e}), we have $\theta _{n}=1-\vartheta _{n}=\sum_{k=n+1}^{\infty
}v_{k}\in(0,1)$. Then $\theta _{n-1}-\theta _{n}=v_{n}>0$ for $n\geq 1$,
that is, the sequence $\left\{ \theta _{n}\right\} _{n\geq 0}$ for $a\in
(0,1/2]$ is decreasing. This gives a positive answer to \cite[Conjecture 3.1]%
{Yang-PEMS-2024}.
\end{remark}

Utilizing the equation (\ref{dmua}) with the absolute monotonicity of $%
S\left( x\right) $ (by Proposition \ref{P1}), we obtain the second and third
new power series expansions involving $\mu _{a}\left( r\right) $.

\begin{theorem}
\label{T2}Let $s_{n}$ be defined in Proposition \ref{P1} for $a\in (0,1/2]$.
The following statements are valid.

(i) We have%
\begin{equation}
\mu _{a}\left( r\right) =\frac{R\left( a\right) }{2}-\ln 2+{\mathrm{arctanh}}%
r^{\prime }-\sum_{n=1}^{\infty }\frac{\phi _{n}}{2n}r^{2n},  \label{mua-ps2a}
\end{equation}%
where $\phi _{n}=\sum_{k=1}^{n}s_{k}W_{n-k}$, $\phi_{1}\geq 0$ and $\phi_{n}>0$ for $n\geq 2$ and satisfies%
\begin{equation}
\sum_{n=1}^{\infty }\frac{\phi _{n}}{2n}=\frac{R\left( a\right) }{2}-\ln 2.
\label{sphin=}
\end{equation}%
Therefore, both functions 
\begin{equation*}
r\mapsto \frac{R\left( a\right) /2-\ln 2+{\mathrm{arctanh}}r^{\prime }-\mu
_{a}\left( r\right) }{r^{2}}
\end{equation*}
and 
\begin{equation*}
r\mapsto -\left[\mu_{a}(r)-\mathrm{arctanh}{r^{\prime }}\right]^{\prime }
\end{equation*}
are AM on $\left( 0,1\right) $.

(ii) We have%
\begin{equation}
\mu _{a}\left( r\right) ={\mathrm{arctanh}}r^{\prime }+r^{\prime
}\sum_{n=0}^{\infty }\varphi _{n}r^{2n},  \label{mua-ps2b}
\end{equation}%
where%
\begin{equation}
\varphi _{n}=W_{n}\sum_{m=n}^{\infty }\frac{s_{m+1}}{\left( 2m+1\right) W_{m}%
}>0  \label{vpn}
\end{equation}%
for $n\geq 0$ with $\varphi _{0}=R\left( a\right) /2-\ln 2>0$. Therefore,
the function $r\mapsto \left[ \mu _{a}\left( r\right) -{\mathrm{arctanh}}%
r^{\prime }\right] /r^{\prime }$ is AM on $\left( 0,1\right) $.
\end{theorem}

\begin{proof}
Applying (\ref{Sx}) to the equation (\ref{dmua}) gives%
\begin{equation}
\frac{d}{dr}\mu _{a}\left( r\right) =-\frac{1}{rr^{\prime 2}F\left(
a,1-a;1;r^{2}\right) ^{2}}=-\frac{1}{r\sqrt{1-r^{2}}}-\frac{1}{r\sqrt{1-r^{2}%
}}\sum_{n=1}^{\infty }s_{n}r^{2n},  \label{dmua-ps2}
\end{equation}%
where $s_{0}=1$, $s_{1}\geq 0$ and  $s_{n}>0$ for $n\geq 2$ by Proposition \ref{P1}.

(i) We first prove (\ref{mua-ps2a}). Since%
\begin{equation*}
\frac{1}{r\sqrt{1-r^{2}}}\sum_{n=1}^{\infty }s_{n}r^{2n}=\sum_{n=1}^{\infty
}\left( \sum_{k=1}^{n}s_{k}W_{n-k}\right) r^{2n-1}
\end{equation*}%
and%
\begin{equation*}
\frac{d}{dr}{\mathrm{arctanh}}r^{\prime }=\frac{1}{2}\frac{d}{dr}\ln \frac{1+%
\sqrt{1-r^{2}}}{1-\sqrt{1-r^{2}}}=-\frac{1}{r\sqrt{1-r^{2}}},
\end{equation*}%
then from (\ref{dmua-ps2}) we obtain 
\begin{equation*}
\frac{d}{dr}\left[ \mu _{a}\left( r\right) -{\mathrm{arctanh}}r^{\prime }%
\right] =-\sum_{n=1}^{\infty }\left({\sum_{k=1}^{n}s_{k}W_{n-k}}\right)r^{2n-1}.
\end{equation*}%
Integrating over $\left[ 0,r\right] $ with (\ref{mua-arth-l0}) leads to%
\begin{equation*}
\mu _{a}\left( r\right) -{\mathrm{arctanh}}r^{\prime }-\left( \frac{R\left(
a\right) }{2}-\ln 2\right) =-\sum_{n=1}^{\infty }\left(\frac{%
\sum_{k=1}^{n}s_{k}W_{n-k}}{2n}r\right)r^{2n},
\end{equation*}%
which implies (\ref{mua-ps2a}). Letting $r\rightarrow 1$ in (\ref{mua-ps2a})
gives (\ref{sphin=}).

(ii) We next prove (\ref{mua-ps2b}). We write (\ref{dmua-ps2}) in the form%
\begin{equation*}
\frac{d}{dr}\left[ \mu _{a}\left( r\right) -{\mathrm{arctanh}}r^{\prime }%
\right] =-\sum_{n=1}^{\infty }s_{n}\frac{r^{2n-1}}{\sqrt{1-r^{2}}}%
=-\sum_{n=0}^{\infty }s_{n+1}\frac{r^{2n+1}}{\sqrt{1-r^{2}}}.
\label{dmua-ps-a}
\end{equation*}%
Integrating over $\left[ r,1\right] $ with (\ref{mua-arth-l1}) and (\ref{sr}%
) leads to%
\begin{equation*}
-\left[ \mu _{a}\left( r\right) -{\mathrm{arctanh}}r^{\prime }\right]
=-\sum_{n=0}^{\infty }s_{n+1}\left( \frac{\sqrt{1-r^{2}}}{\left( 2n+1\right)
W_{n}}\sum_{k=0}^{n}W_{k}r^{2k}\right) ;  \label{mua-ps-a0}
\end{equation*}%
that is,%
\begin{equation*}
\mu _{a}\left( r\right) -{\mathrm{arctanh}}r^{\prime }=r^{\prime
}\sum_{n=0}^{\infty }\varphi _{n}r^{2n},
\end{equation*}%
where $\varphi _{n}$ is defined by (\ref{vpn}). Letting $r\rightarrow 0$ in (%
\ref{mua-ps2b}) and using (\ref{mua-arth-l0}) yield $\varphi _{0}=R\left(
a\right) /2-\ln 2>0$.

This completes the proof.
\end{proof}

\begin{remark}
By (\ref{mua-ps2a}), we have%
\begin{equation*}
\left[ \mu _{a}\left( r\right) -{\mathrm{arctanh}}r^{\prime }\right]
^{\left( k\right) }<0
\end{equation*}%
for $k\geq 1$, which extends P7 \cite[Theorem 1.23 (1)]{Qiu-FM-12-2000}.
\end{remark}

\begin{remark}
The known power series expansion (\ref{mua-ps0}) can also be derived from
the second new one (\ref{mua-ps2a}). In fact, since%
\begin{equation*}
\ln \frac{1+\sqrt{1-r^{2}}}{2}=-\sum_{n=1}^{\infty }\frac{W_{n}}{2n}r^{2n}.
\end{equation*}%
(\ref{mua-ps2a}) can be written as%
\begin{equation*}
\mu _{a}\left( r\right) =\frac{R\left( a\right) }{2}-\ln
r-\sum_{n=1}^{\infty }\frac{\phi _{n}+W_{n}}{2n}r^{2n}.  \label{mua-ps2ae}
\end{equation*}%
This together with (\ref{mua-ps0}) yields%
\begin{equation*}
\theta _{n}=\phi _{n}+W_{n}=\sum_{k=0}^{n}s_{k}W_{n-k},
\end{equation*}%
which offers a new property of $\theta _{n}$ that $\theta _{1}\geq W_{1}$ and  $\theta _{n}>W_{n}$ for $n\geq 2$. Moreover, comparing (\ref{Tx}) and (\ref{Sx}), we have%
\begin{equation*}
s_{n}=\sum_{k=0}^{n}\frac{W_{k}}{1-2k}\theta _{n-k},
\end{equation*}%
which, due to $s_{1}\geq 0$ and $s_{n}>0$ for $n\geq 2$, implies $\theta_{1}\geq W_{1}=1/2$ and 
\begin{equation*}
\theta _{n}>\sum_{k=1}^{n}\frac{W_{k}}{2k-1}\theta _{n-k}
\end{equation*}%
for $n\geq 2$.
\end{remark}

\begin{remark}
By (\ref{vpn}), we have%
\begin{equation}
\frac{\varphi _{n-1}}{W_{n-1}}-\frac{\varphi _{n}}{W_{n}}=\frac{s_{n}}{%
\left( 2n-1\right) W_{n-1}}\text{ \ for }n\geq 1\text{,}  \label{vn/Wn-rr}
\end{equation}%
which is equivalent to%
\begin{equation*}
\left( 2n-1\right) \varphi _{n-1}-2n\varphi _{n}=s_{n}.
\end{equation*}%
Since $s_{n}\geq 0$ for $n\geq 0$, the recurrence relation (\ref{vn/Wn-rr})
implies that the sequence $\left\{ \varphi _{n}/W_{n}\right\} _{n\geq 0}$ is
decreasing. This means that the sequence $\left\{ \varphi _{n}\right\}
_{n\geq 0}$ is also decreasing since%
\begin{equation}
\varphi _{n-1}\geq \frac{W_{n-1}}{W_{n}}\varphi _{n}=\frac{n}{n-1/2}\varphi
_{n}> \varphi _{n}  \label{vn-1>vn}
\end{equation}%
for $n\geq 1$.
\end{remark}

\medskip
\section{Further results on absolute monotonicity of combinations involving $%
\protect\mu_{a}(r)$}

\begin{proposition}
The functions%
\begin{align*}
y_{1}\left( r\right)=&\frac{\mu_{a}\left( r\right) +\ln r}{r^{\prime }} \\
y_{2}\left( r\right) =&\frac{r^{\prime 2}}{r^{4}}\left( \mu _{a}\left(
r\right) +\ln r-\frac{R\left( a\right) }{2}\right) +\frac{a^2+(1-a)^2}{2r^{2}%
}, \\
y_{3}\left(r\right)=&\frac{R\left( a\right) /2-\ln 2+r^{\prime}\left[ {%
\mathrm{arctanh}}r^{\prime }-\mu _{a}\left( r\right) \right]}{r^{2}}
\end{align*}%
are all AM on $\left( 0,1\right) $.
\end{proposition}

\begin{proof}
(i) Since%
\begin{equation*}
{\mathrm{arctanh}}r^{\prime }=\ln \frac{1+r^{\prime }}{r}=\ln \left(
1+r^{\prime }\right) -\ln r,
\end{equation*}%
we have%
\begin{equation*}
\frac{\mu _{a}\left( r\right) +\ln r}{r^{\prime }}=\frac{\mu _{a}\left(
r\right) -{\mathrm{arctanh}}r^{\prime }}{r^{\prime }}+\frac{\ln \left(
1+r^{\prime }\right) }{r^{\prime }}.
\end{equation*}%
If we prove that $\ln \left( 1+r^{\prime }\right) /r^{\prime }$ is AM in $r$
on $\left( 0,1\right) $, then so is $y_{1}\left( r\right) =\left( \mu
_{a}\left( r\right) +\ln r\right) /r^{\prime }$. Now, by (\ref{ln1+r'/r/-ps}%
) and (\ref{on}), 
\begin{align*}
\frac{\ln \left( 1+r^{\prime }\right) }{r^{\prime }}=&\frac{1}{r^{\prime }}%
\ln \frac{1+r^{\prime }}{2}+\frac{1}{r^{\prime }}\ln 2=\sum_{n=1}^{\infty
}\omega _{n}r^{2n}+\left( \ln 2\right) \sum_{n=0}^{\infty }W_{n}r^{2n} \\
=&\ln 2+\sum_{n=1}^{\infty }\left( \omega _{n}+\left( \ln 2\right)
W_{n}\right) r^{2n},
\end{align*}%
where%
\begin{align*}
\omega _{n}+\left( \ln 2\right) W_{n} =&\frac{W_{n}}{2}\left[ {\psi}\left(
n+1\right) -\ln 4-{\psi}\left( n+\frac{1}{2}\right) \right] +\left( \ln
2\right) W_{n} \\
=&\frac{W_{n}}{2}\left[ {\psi}\left( n+1\right) -{\psi}\left( n+\frac{1}{2}%
\right) \right] >0
\end{align*}%
for $n\geq 1$. Hence, the function $\ln [\left(1+r^{\prime}\right)
/r^{\prime}]$ is AM in $r$ on $\left( 0,1\right) $.

(ii) Using (\ref{mua-ps0}), we have%
\begin{align*}
y_{2}\left(r\right)=&\frac{r^{\prime 2}}{r^{4}}\left( -\sum_{n=1}^{\infty }%
\frac{\theta _{n}}{2n}r^{2n}\right) +\frac{a^2+(1-a)^2}{2r^{2}}\\
=&\frac{1}{r^{4}}\left(
\sum_{n=1}^{\infty }\frac{\theta _{n}}{2n}r^{2n+2}-\sum_{n=1}^{\infty }\frac{%
\theta _{n}}{2n}r^{2n}\right) +\frac{a^2+(1-a)^2}{2r^{2}} \\
=&\sum_{n=2}^{\infty }\left( \frac{\theta_{n-1}}{2\left( n-1\right) }-\frac{%
\theta _{n}}{2n}\right) r^{2n-4}-\frac{\theta _{1}}{2r^{2}}+\frac{a^2+(1-a)^2%
}{2r^{2}}.
\end{align*}%
By Remark \ref{R-thn-varn}, $\theta _{n-1}>\theta _{n}$, so $\theta
_{n-1}/\left( 2n-2\right) -\theta _{n}/2n>0$. This with $\theta
_{1}=a^2+(1-a)^2$ means that $y_{2}\left( r\right) $ is AM on $\left(
0,1\right) $.

(iii) Using (\ref{mua-ps2b}), we have%
\begin{align*}
y_{3}\left( r\right)=&\frac{R\left( a\right) /2-\ln 2-\left( 1-r^{2}\right)
\sum_{n=0}^{\infty }\varphi _{n}r^{2n}}{r^{2}} \\
=&\frac{R\left( a\right) /2-\ln 2-\varphi _{0}+\sum_{n=1}^{\infty }\left(
\varphi_{n-1}-\varphi _{n}\right) r^{2n}}{r^{2}}.
\end{align*}%
By (\ref{vn-1>vn}) with $\varphi _{0}=R\left( a\right) /2-\ln 2$, it follows
that%
\begin{equation*}
y_{3}\left( r\right) =\sum_{n=1}^{\infty }\left( \varphi _{n-1}-\varphi
_{n}\right) r^{2n-2}
\end{equation*}%
is AM on $\left( 0,1\right) $.

This completes the proof.
\end{proof}

Applying Lemma \ref{L--h'-1/h-am}, we derive the following absolute monotonicity results.

\begin{proposition}
\label{P-y4-y7-am}Let $p>0$. The following functions%
\begin{equation*}
y_{4}\left( r\right)=\frac{1}{\left( \mu _{a}\left( r\right) +\ln r\right)
^{p}}, \quad y_{5}\left( r\right) =-\ln \left(\mu_{a}\left(r\right)+\ln
r\right),
\end{equation*}
\begin{equation*}
y_{6}\left( r\right)=\frac{1}{\left(\mu _{a}\left( r\right)-{\mathrm{arctanh}%
}r^{\prime }\right)^{p}},\quad y_{7}\left( r\right)=-\ln \left( \mu
_{a}\left( r\right) -{\mathrm{arctanh}}r^{\prime }\right)
\end{equation*}
are all AM in $r$ on $\left(0,1\right)$.
\end{proposition}

\begin{proof}
Note that $\mu _{a}\left( r\right) +\ln r>0$ for $r\in \left( 0,1\right) $,
and by (\ref{mua-ps0}), $-\left[ \mu _{a}\left( r\right) +\ln r\right]
^{\prime }$ is AM on $\left( 0,1\right) $. It then follows from Lemma \ref%
{L--h'-1/h-am} that $y_{4}\left( r\right) $ and $y_{5}\left( r\right) $ are
AM on $\left(0,1\right)$. Similarly, since $\mu _{a}\left( r\right) -{%
\mathrm{arctanh}}r^{\prime }>0$ for $r\in \left( 0,1\right) $, and by (\ref%
{mua-ps2a}), $-\left[ \mu _{a}\left( r\right) -{\mathrm{arctanh}}r^{\prime }%
\right] ^{\prime }$ is AM on $\left( 0,1\right) $. It then follows from
Lemma \ref{L--h'-1/h-am} that $y_{6}\left( r\right) $ and $y_{7}\left(
r\right) $ are AM on $\left( 0,1\right) $.
\end{proof}

\begin{proposition}
The following functions 
\begin{equation*}
y_{8}\left(r\right)=\frac{r}{r^{\prime }}\exp\left(\mu _{a}\left( r\right)-%
\frac{R\left( a\right) }{2}\right), \quad y_{9}\left(r\right)=1-r\exp \left(
\mu _{a}\left( r\right) -\frac{R\left( a\right) }{2}\right),
\end{equation*}
\begin{equation*}
y_{10}\left( r\right)=1-\frac{2r}{1+r^{\prime }}\exp \left( \mu _{a}\left(
r\right) -\frac{R\left( a\right) }{2}\right)
\end{equation*}
are AM in $r$ on $\left( 0,1\right)$.
\end{proposition}

\begin{proof}
(i) By (\ref{mua-ps1}), it is clear that%
\begin{equation*}
y_{8}\left( r\right) =\exp \left( \mu _{a}\left( r\right) +\ln \frac{r}{%
r^{\prime }}-\frac{R\left( a\right) }{2}\right) =\exp \left(
\sum_{n=1}^{\infty }\frac{\vartheta _{n}}{2n}r^{2n}\right)
\end{equation*}%
is AM on $\left( 0,1\right) $.

(ii) Write%
\begin{equation*}
y_{9}\left( r\right) =1-\exp\left( \mu _{a}\left( r\right) +\ln r-\frac{%
R\left( a\right) }{2}\right).
\end{equation*}%
Differentiation yields%
\begin{align}
y_{9}^{\prime}\left(r\right) =&\left(\frac{1}{rr^{\prime 2}F\left(
a,1-a;1;r^{2}\right)^2}-\frac{1}{r}\right) r\exp \left( \mu _{a}\left(
r\right) -\frac{R\left( a\right) }{2}\right)  \label{eqy9-1} \\
=&\frac{1}{r}\left( \frac{1}{r^{\prime }F\left( a,1-a;1;r^{2}\right)^2}%
-r^{\prime }\right)\left[ \frac{r}{r^{\prime }}\exp\left( \mu _{a}\left(
r\right)-\frac{R\left( a\right) }{2}\right)\right].  \notag
\end{align}%
The first factor, by (\ref{Sx}), can be written as%
\begin{equation}
\frac{1}{r}\left( \sum_{n=0}^{\infty }s_{n}r^{2n}-\sum_{n=0}^{\infty }\frac{%
W_{n}}{1-2n}r^{2n}\right) =\sum_{n=1}^{\infty }\left( s_{n}+\frac{W_{n}}{2n-1%
}\right) r^{2n-1},  \label{eqy9-2}
\end{equation}%
which, due to $s_{n}>0$, is AM in $r$ on $\left( 0,1\right) $; the second
factor equals to $y_{8}\left( r\right) $, which has been proven to be AM on $%
\left( 0,1\right) $. Consequently, $y_{9}^{\prime }\left( r\right) $ is AM
in $r$ on $\left( 0,1\right) $. It then follows from $y_{9}\left( 0\right)
=0 $ that $y_{9}\left( r\right) $ is AM in $r$ on $\left( 0,1\right) $.

(iii) Write%
\begin{equation*}
y_{10}\left( r\right) =1-\exp \left( \mu _{a}\left( r\right) -{\mathrm{%
arctanh}}r^{\prime }-\frac{R\left( a\right) }{2}+\ln 2\right) .
\end{equation*}%
Differentiation yields%
\begin{align*}
y_{10}^{\prime }\left( r\right)=&\left( \frac{1}{rr^{\prime 2}F\left(
a,1-a;1;r^{2}\right) }-\frac{1}{rr^{\prime }}\right) \exp \left( \mu
_{a}\left( r\right) -{\mathrm{arctanh}}r^{\prime }-\frac{R\left( a\right) }{2%
}+\ln 2\right) \\
=&\frac{1}{r}\left( \frac{1}{r^{\prime }F\left( a,1-a;1;r^{2}\right) }%
-1\right)\left(\frac{2}{1+r^{\prime}}\right)\left[\frac{r}{r^{\prime }}\exp
\left( \mu _{a}\left( r\right) -\frac{R\left( a\right) }{2}\right)\right].
\end{align*}

The first factor, by (\ref{Sx}), can be written as%
\begin{equation*}
\frac{1}{r}\left( \sum_{n=0}^{\infty }s_{n}r^{2n}-1\right)
=\sum_{n=1}^{\infty }s_{n}r^{2n-1},
\end{equation*}%
which, due to $s_{n}\geq 0$, is AM in $r$ on $\left( 0,1\right) $; the second
factor, by rationalizing the denominator, can be written as%
\begin{equation*}
\frac{2(1-r^{\prime})}{r^{2}}=\frac{2}{r^{2}}\left( 1-\sum_{n=0}^{\infty }%
\frac{W_{n}}{1-2n}r^{2n}\right)=\sum_{n=1}^{\infty }\frac{2W_{n}}{2n-1}%
r^{2n-2},
\end{equation*}%
which is clearly AM in $r$ on $\left(0,1\right) $; the third factor is AM
in $r$ on $\left( 0,1\right) $. Hence, $y_{10}^{\prime }\left( r\right) $ is
AM in $r$ on $(0,1)$. It then follows from $y_{10}\left(0^+\right)=0$ that $y_{10}\left( r\right) $ is AM in $r$ on $\left(
0,1\right) $.

This completes the proof.
\end{proof}

\begin{remark}
(i) Since $re^{\mu _{a}\left( r\right) }=e^{R\left( a\right) /2}-e^{R\left(
a\right) /2}y_{9}\left( r\right) $, the absolute monotonicity of $%
y_{9}\left( r\right) $ implies%
\begin{equation*}
\left[ re^{\mu _{a}\left( r\right) }\right] ^{\left( k\right) }=-e^{R\left(
a\right) /2}y_{9}^{\left( k\right) }\left( r\right) \leq 0\text{ for }k\in 
\mathbb{N}\text{.}
\end{equation*}%
This extends P5 \cite[Theorem 1.4 (3)]{Qiu-JMA-30-1999}. Furthermore, by %
\eqref{eqy9-1} and \eqref{eqy9-2}, we have $y_{9}(0^+)=0$, so that 
\begin{equation*}
\frac{e^{R(a/2)}-re^{\mu_{a}(r)}}{r^{2}}
\end{equation*}
is AM on $(0,1)$, which extends \cite[Theorem 3.6(2)]{WCZ-Ramanujan-2019}.

(ii) The absolute monotonicity of $y_{10}\left( r\right) $ with $%
y_{10}\left(0^+\right) =0$ implies that the function 
\begin{equation*}
\exp \left( \frac{R\left( a\right) }{2}-\ln 2\right) \frac{y_{10}\left(
r\right) }{r^{2}}=\frac{\exp \left( R\left( a\right) /2-\ln 2\right) -\exp
\left( \mu _{a}\left( r\right) -{\mathrm{arctanh}}r^{\prime }\right) }{r^{2}}
\end{equation*}%
is AM in $r$ on $\left( 0,1\right) $. This extends P6 \cite[Theorem 3.1]%
{Wang-PM-9-2019}.
\end{remark}

\begin{proposition}
For $t\in \left( 0,1\right) $, the functions%
\begin{equation*}
r\mapsto \mu _{a}\left( rt\right) -\mu _{a}\left( r\right) \text{ \ and \ }%
r\mapsto \frac{\mu _{a}\left( rt\right) +\ln \left( rt\right) }{\mu
_{a}\left( r\right) +\ln r}
\end{equation*}%
are AM on $\left( 0,1\right) $.
\end{proposition}

\begin{proof}
Using (\ref{mua-ps0}) yields%
\begin{equation}
\mu _{a}\left( rt\right) -\mu _{a}\left( r\right) =\ln \frac{1}{t}%
+\sum_{n=1}^{\infty }\frac{\theta _{n}}{2n}\left( 1-t^{2n}\right) r^{2n},
\label{muart-muar-ps}
\end{equation}%
which is AM in $r$ on $\left( 0,1\right) $. Writing%
\begin{equation*}
\frac{\mu _{a}\left( rt\right) +\ln \left( rt\right) }{\mu _{a}\left(
r\right) +\ln r}=1+\frac{\mu _{a}\left( rt\right) -\mu _{a}\left( r\right)
+\ln t}{\mu _{a}\left( r\right) +\ln r}.
\end{equation*}%
By (\ref{muart-muar-ps}), $\mu _{a}\left( rt\right) -\mu _{a}\left( r\right)
+\ln t$ is AM in $r$ on $\left( 0,1\right) $; by Proposition \ref{P-y4-y7-am}%
, $1/\left[ \mu _{a}\left( r\right) +\ln r\right] $ is AM in $r$ on $\left(
0,1\right) $. Hence, $r\mapsto \left[ \mu _{a}\left( rt\right) +\ln \left(
rt\right) \right] /\left[ \mu _{a}\left( r\right) +\ln r\right] $ is also AM
on $\left( 0,1\right) $.

This completes the proof.
\end{proof}

\begin{remark}
The absolute monotonicity of the functions $r\mapsto \mu _{a}\left(
rt\right) -\mu _{a}\left( r\right) $ extends the first result of P8 \cite[%
Theorem 1.23 (2)]{Qiu-FM-12-2000}. Additionally, since $1/\mu _{a}\left(
r\right) $ is positive and increasing in $r$ on $\left( 0,1\right) $, the
function 
\begin{equation*}
\frac{1}{\mu _{a}\left( r\right) }\times \left[ \mu _{a}\left( rt\right)
-\mu _{a}\left( r\right) \right] =\frac{\mu _{a}\left( rt\right) }{\mu
_{a}\left( r\right) }-1
\end{equation*}%
is also strictly increasing on $\left( 0,1\right) $, and hence, so is $\mu
_{a}\left( rt\right) /\mu _{a}\left( r\right) $ in $r$ on $\left( 0,1\right) 
$. This offers a simple proof of the second result of P8 \cite[Theorem 1.23
(2)]{Qiu-FM-12-2000}.
\end{remark}

\medskip

\section{Inequalities for $\protect\mu_{a}(r)$ with applications}

In this section, we derive several inequalities for $\mu_{a}(r)$ based on
our main results established in Section 4. First, the absolute monotonicity
results in Theorems \ref{T1} and \ref{T2} imply that both functions 
\begin{align*}
\xi_{1}(r)&=\frac{\mu_{a}(r)-\frac{R(a)}{2}+\ln\frac{r}{r^{\prime }}-\frac{%
\vartheta_{1}}{2}r^2-\frac{\vartheta_{2}}{4}r^4}{r^6}, \\
\xi_{2}(r)&=\frac{\frac{R(a)}{2}-\ln{2}+\mathrm{arctanh}{r^{\prime }}%
-\mu_{a}(r)-\frac{\phi_{1}}{2}r^2-\frac{\phi_{2}}{4}r^4}{r^6}
\end{align*}
are strictly increasing on $(0,1)$. Then it is not difficult to check that $%
\vartheta_{1}=v_{1}=2a(1-a)$, 
\begin{equation*}
\vartheta_{2}=v_{1}+v_{2}=\frac{a(1-a)(5a^2-5a+6)}{2}
\end{equation*}
\begin{equation*}
\vartheta_{3}=v_{1}+v_{2}+v_{3}=\frac{a(1-a)(46a^4-92a^3+137a^2-91a+66)}{18},
\end{equation*}
\begin{equation*}
\phi_{1}=s_{1}W_{0}=s_{1}=\frac{1}{2}(1-2a)^2,
\end{equation*}
\begin{equation*}
\phi_{2}=s_{1}W_{1}+s_{2}W_{0}=\frac{20a^4-40a^3+44a^2-24a+5}{8},
\end{equation*}
\begin{equation*}
\phi_{3}=s_{1}W_{2}+s_{2}W_{1}+s_{3}W_{0}=\frac{%
386a^6-1104a^5+1832a^4-1824a^3+1256a^2-528a+99}{144},
\end{equation*}
where $v_{n}$ is defined in \eqref{Vx} with 
\begin{equation*}
v_{1}=2a(1-a), \quad v_{2}=\frac{1}{2}a(1-a)(5a^2-5a+2)
\end{equation*}
and 
\begin{equation*}
v_{3}=\frac{1}{9}a(1-a)(23a^4-46a^3+46a^2-23a+6),
\end{equation*}
and $s_{n}$ is defined in \eqref{Sx} with 
\begin{equation*}
s_{1}=\frac{1}{2}(1-2a)^2,\quad s_{2}=\frac{1}{8}\left(2a^2-2a+1\right)%
\left(10a^2-10a+3\right),
\end{equation*}
and 
\begin{equation*}
s_{3}=\frac{368a^6-1104a^5+1652a^4-1464a^3+824a^2-276a+45}{144}.
\end{equation*}

Next, by calculation we obtain 
\begin{equation}
\lim_{r\rightarrow 0^+}\xi_{1}(r)=\frac{\vartheta_{3}}{6}, \quad
\lim_{r\rightarrow \sqrt{2}/2^-}\xi_{1}(r)=\vartheta_{3}^*,\quad
\lim_{r\rightarrow 1^-}\xi_{1}(r)=\infty,  \label{limting vaule1}
\end{equation}
\begin{equation}
\lim_{r\rightarrow 0^+}\xi_{2}(r)=\frac{\phi_{3}}{6},\quad
\lim_{r\rightarrow \sqrt{2}/2^-}\xi_{2}(r)=\phi_{3}^*,\quad
\lim_{r\rightarrow 1^-}\xi_{2}(r)=\sum_{n=3}^{\infty}\frac{\phi_{n}}{2n},
\label{limting vaule2}
\end{equation}
where 
\begin{equation*}
\vartheta_{3}^*=\frac{4\pi}{\sin{\pi a}}-4 R(a)-4a(1-a)-\frac{%
a(1-a)(5a^2-5a+6)}{4},
\end{equation*}
\begin{equation*}
\phi_{3}^*=4R(a)-12\ln{2}+8\ln(2+\sqrt{2})-2\phi_{1}-\frac{\phi_{2}}{2}-%
\frac{4\pi}{\sin{\pi a}}.
\end{equation*}

Now, from the monotoncity properties of $\xi_{1}(r)$ and $\xi_{2}(r)$ and
limiting values \eqref{limting vaule1} and \eqref{limting vaule2} together
with $\mu_{a}(r)\mu_{a}(r^{\prime })={\pi^2}/[4\sin^2(\pi a)]$, we obtain the
following proposition immediately.

\begin{proposition}
Let $a\in(0,1/2]$ and $r\in(0,1)$. Define 
\begin{equation*}
L(r)=\frac{R(a)}{2}-\ln\frac{r}{r^{\prime }}+a(1-a)r^2+\frac{%
a(1-a)(5a^2-5a+6)}{8}r^4,
\end{equation*}
\begin{equation*}
U(r)=\frac{R(a)}{2}-\ln{2}+\mathrm{arctanh}{r^{\prime }}-\frac{(1-2a)^2}{4}%
r^2-\left(\frac{20a^4-40a^3+44a^2-24a+5}{32}\right)r^4,
\end{equation*}
\begin{equation*}
L_{1}(r)=L(r)+\frac{\vartheta_{3}}{6}r^6, \quad
U_{1}(r)=L(r)+\vartheta_{3}^*r^6,
\end{equation*}
\begin{equation*}
L_{2}(r)=U(r)-\sum_{n=3}^{\infty}\frac{\phi_{n}}{2n}r^6,\quad U_{2}(r)=U(r)-%
\frac{\phi_{3}}{6}r^6
\end{equation*}
\begin{equation*}
L_{2}^*(r)=U(r)-\left[4R(a)-12\ln{2}+8\ln(2+\sqrt{2})-2\phi_{1}-\frac{%
\phi_{2}}{2}-\frac{4\pi}{\sin{\pi a}}\right]r^6.
\end{equation*}
Then for $r\in(0,\sqrt{2}/2)$, 
\begin{equation*}
\max\{L_{1}(r),L_{2}(r)\}<\mu_{a}(r)<\min\{U_{1}(r), U_{2}(r)\},
\end{equation*}
and for $r\in(\sqrt{2}/2,1)$, 
\begin{align*}
&\max\left\{ \frac{\pi^2}{4\sin^2{(\pi a) }U_{1}(r^{\prime })}, \frac{\pi^2}{%
4\sin^2{(\pi a) }U_{2}(r^{\prime })}\right\} <\mu_{a}(r) \\
&<\min\left\{\frac{\pi^2}{4\sin^2{(\pi a)}L_{1}(r^{\prime })},\frac{\pi^2}{%
4\sin^2{(\pi a)}L_{2}(r^{\prime })}\right\}.
\end{align*}
\end{proposition}

Besides, the absolute monotonicity of $r\mapsto 1-\exp \left( \mu _{a}\left(
r\right) +\ln r-\frac{R\left( a\right) }{2}\right)$ on $(0,1)$ states that
the function 
\begin{equation*}
\xi_{3}(r)=\frac{e^{R(a)/2}-e^{\mu_{a}(r)+\ln{r}%
}-e^{R(a)/2}([a^2+(1-a)^2]/2) r^2}{r^{4}}
\end{equation*}
is strictly increasing on $(0,1)$. Moreover, 
\begin{equation*}
\lim_{r\rightarrow 1^-}\xi_{3}(r) =e^{R(a)/2}-1-e^{R(a)/2}\left[\frac{%
a^2+(1-a)^2}{2}\right].
\end{equation*}
By \eqref{Tx}, one has 
\begin{align*}
&\lim_{r\rightarrow 0^+}\frac{e^{R(a)/2}-e^{\mu_{a}(r)+\ln{r}%
}-e^{R(a)/2}([a^2+(1-a)^2]/2) r^2}{r^4} \\
=&\lim_{r\rightarrow 0^+}\frac{e^{\mu_{a}(r)+\ln{r}}\left(\frac{1}{%
rr^{\prime 2}F\left(a,1-a;1;r^{2}\right)^2}-\frac{1}{r}\right)
-e^{R(a)/2}[a^2+(1-a)^2]r}{r^3} \\
=&\lim_{r\rightarrow 0^+}\frac{e^{\mu_{a}(r)+\ln{r}}\sum_{n=1}^{\infty}%
\theta_{n}r^{2n-2}-e^{R(a)/2}[a^2+(1-a)^2]}{r^2} \\
=&\lim_{r\rightarrow 0^+}-[a^2+(1-a)^2]\left(\frac{e^{R(a/2)}-e^{\mu_{a}(r)+%
\ln{r}}}{r^2}\right)+e^{\mu_{a}(r)+\ln{r}}\sum_{n=2}^{\infty}%
\theta_{n}r^{2n-4} \\
\ =&e^{R(a)/2}\theta_{2}-e^{R(a)/2}\frac{\left[a^2+(1-a)^2\right]^2}{2} \\
=&\frac{e^{R(a)/2}(a^2-a+1)^2}{2}.
\end{align*}
Here we use the value 
\begin{equation*}
\theta_{2}=\frac{5a^4-10a^3+11a^2-6a+2}{2}.
\end{equation*}
Then we have the following assertion.

\begin{proposition}
Let $a\in(0,1/2]$ and $r\in(0,1)$, and let 
\begin{equation}
U^*(r)=1-\frac{a^2+(1-a)^2}{2}r^2 -\frac{(a^2-a+1)^2}{2}r^4.  \label{USTARR}
\end{equation}
Then the inequality 
\begin{equation}
\exp{\left(\mu_{a}(r)+\ln{r}\right)}<e^{R(a)/2}U^*(r).  \label{upperbound}
\end{equation}
holds for all $r\in(0,1)$.
\end{proposition}


\begin{lemma}
\cite[Corollary]{WZC-2007-JMAA}\label{ar}Let $a(r)$ be a real function on $%
(0,1)$, then  
\begin{equation}  \label{varphip}
\varphi_{1/K}(a, r)>r^K {\exp[(1-K)a(r)]}
\end{equation}
for all $r\in(0,1)$ and $K>1$ if and only if $a(r)\geq \mu_{a}(r)+\ln{r}$.
\end{lemma}

Finally, by Lemma \ref{ar} and \eqref{upperbound}, we get the following
Corollary \ref{Coro1}, which improve the previous inequality in \cite[%
corollary 3.7]{Wang-OM-17-2019}.

\begin{corollary}
\label{Coro1} Let $a\in(0,1/2]$, $r\in(0,1)$ and $K>1$, then the solution to
Ramanujan's generalized modular equation $\varphi_{1/K}(a,r)$ satisfies  
\begin{equation*}
\varphi_{1/K}(a, r)>r^K {\exp[(1-K)e^{R(a)/2}U^*(r)]},
\end{equation*}
where $U^*(r)$ is defined in \eqref{USTARR}.
\end{corollary}

\medskip
\section{Appendix: Power series expansions of several elementary functions}

Let%
\begin{equation*}
W_{n}=\frac{\Gamma \left( n+1/2\right) }{\Gamma \left( 1/2\right) \Gamma
\left( n+1\right) }
\end{equation*}%
be the Wallis ratio, which satisfies the recurrence relation%
\begin{equation*}
W_{n+1}=\frac{n+1/2}{n+1}W_{n}.
\end{equation*}

Employing $W_{n}$ yields 
\begin{equation*}
\sqrt{1-x}=-\sum_{n=0}^{\infty }\frac{W_{n}}{2n-1}x^{n}, \quad \frac{1}{\sqrt{1-x}}=\sum_{n=0}^{\infty }W_{n}x^{n}.
\end{equation*}
Furthermore, 
\begin{equation*}
\ln \frac{1+\sqrt{1-x}}{2}=-\sum_{n=1}^{\infty }\frac{W_{n}}{2n}x^{n},
\end{equation*}%
which can be derived by 
\begin{equation*}
\frac{\mathrm{d}}{\mathrm{d}x}\ln \frac{1+\sqrt{1-x}}{2}=\frac{1}{2x}\left(
1-\frac{1}{\sqrt{1-x}}\right) =-\frac{1}{2}\sum_{n=1}^{\infty}W_{n}x^{n-1},
\end{equation*}%
and 
\begin{equation*}
\ln \frac{1+\sqrt{1-x}}{2}=\int_{0}^{x}\left( \frac{\mbox{d}}{\mbox{d}t}\ln \frac{1+\sqrt{%
1-t}}{2}\right) \mbox{d}t=-\sum_{n=1}^{\infty }\frac{W_{n}}{2n}x^{n}.
\end{equation*}

\begin{proposition}
Let $x\in (0,1)$. Then%
\begin{equation}
\frac{1}{\sqrt{1-x}}\ln \frac{1+\sqrt{1-x}}{2}=\sum_{n=1}^{\infty }\omega
_{n}x^{n},  \label{ln1+r'/r/-ps}
\end{equation}%
where%
\begin{equation}
\omega _{n}=\frac{W_{n}}{2}\left[ {\psi }\left( n+1\right) -\ln {4}-{\psi }%
\left( n+\frac{1}{2}\right) \right] .  \label{on}
\end{equation}
\end{proposition}

\begin{proof}
We write (\ref{ln1+r'/r/-ps}) as%
\begin{equation*}
\ln \frac{1+\sqrt{1-x}}{2}=\sqrt{1-x}\sum_{n=0}^{\infty }\omega _{n}x^{n}.
\end{equation*}
Putting $x=0$ in the above equation yields $\omega _{0}=0$. Differentiation
of both sides gives%
\begin{equation*}
\frac{1}{2x}\left( 1-\frac{1}{\sqrt{1-x}}\right) =\sqrt{1-x}%
\sum_{n=0}^{\infty }n\omega _{n}x^{n-1}-\frac{1}{2\sqrt{1-x}}%
\sum_{n=0}^{\infty }\omega _{n}x^{n}.
\end{equation*}%
Muitplying $2x\sqrt{1-x}$ on both sides yields%
\begin{equation*}
\sqrt{1-x}-1=\left( 1-x\right) \sum_{n=0}^{\infty }2n\omega
_{n}x^{n}-\sum_{n=0}^{\infty }\omega _{n}x^{n+1}.
\end{equation*}%
Expanding in power series reveals%
\begin{equation*}
-\sum_{n=1}^{\infty }\frac{W_{n}}{2n-1}x^{n}=\sum_{n=1}^{\infty }2n\omega
_{n}x^{n}-\sum_{n=1}^{\infty }\left( 2n-1\right) \omega
_{n-1}x^{n}=\sum_{n=1}^{\infty }\left( 2n\omega _{n}-\left( 2n-1\right)
\omega _{n-1}\right) x^{n},
\end{equation*}%
then comparing coefficients of $x^{n}$ gives 
\begin{equation*}
2n\omega _{n}-\left( 2n-1\right) \omega _{n-1}=-\frac{W_{n}}{2n-1},
\end{equation*}
for $n\geq 1$, that is, 
\begin{equation*}
\frac{\omega_{n}}{W_{n}}-\frac{\omega_{n-1}}{W_{n-1}}=\frac{1}{2n}-\frac{1}{%
2n-1}.
\end{equation*}
Solving this recurrence equation for $\omega _{n}$ yields (\ref{on}).
\end{proof}

\medskip
{\bf Author contributions}: Miao-Kun Wang and Zhen-Hang Yang jointly proved the main theoretical results of this paper. All authors read and reviewed the manuscript.

{\bf Funding}:
The work of the first author was supported by  Zhejiang Provincial Natural Science Foundation of China under Grant No. LY24A010011, and Huzhou Natural Science Foundation of China under Grant No. 2025YZ29.

{\bf Data availability}: No datasets were generated or analysed during the current study.

{\bf Declarations}

{\bf Competing interest}: The authors declare no competing interests.

{\bf Ethical approval}: Not applicable.

\end{document}